\documentclass[11pt,letterpaper]{amsart}
\usepackage[hmargin=2.85cm,vmargin=2.5cm]{geometry}
\usepackage{amssymb}
\usepackage[hidelinks]{hyperref}
\hypersetup{pdftitle={Kusner's conjecture is false for p = 1: Equilateral sets beyond every linear bound},
  pdfauthor={Logan R. Chalmers and Aran S. Ziegler}}
\newtheorem{theorem}{Theorem}[section]
\newtheorem{proposition}[theorem]{Proposition}
\newtheorem{corollary}[theorem]{Corollary}
\newtheorem{lemma}[theorem]{Lemma}
\newcommand{\R}{\mathbb R}
\newcommand{\F}{\mathbb F}
\newcommand{\ind}{\mathbf 1}
\newcommand{\abs}[1]{\lvert #1\rvert}
\newcommand{\card}[1]{\lvert #1\rvert}
\newcommand{\GF}{\operatorname{GF}}
\newcommand{\dchi}[1]{\Delta\chi_{#1}}
\newcommand{\equi}{e(\ell_1^d)}
\newcommand{\doi}[2]{\href{https://doi.org/#1}{#2}}
\newcommand{\arxiv}[1]{\href{https://arxiv.org/abs/#1}{arXiv:#1}}
\begin{document}
\title[Equilateral sets beyond every linear bound]{Kusner's conjecture is false for $p=1$:\\
Equilateral sets beyond every linear bound}
\author{Logan R. Chalmers}
\address{University of Otago, Dunedin 9016, New Zealand}
\email{logan.chalmers@postgrad.otago.ac.nz}
\author{Aran S. Ziegler}
\address{Auckland University of Technology, Auckland 1010, New Zealand}
\email{pvx6961@autuni.ac.nz}

\begin{abstract}
We disprove Kusner's conjecture that the maximum number of pairwise
equidistant points in $\mathbb{R}^d$ under the Manhattan metric is
$2d$. We show that the number of such points can be arbitrarily
large relative to the dimension of the ambient space. For every
positive integer $r$, we construct $rd+1$ points in some $\mathbb{R}^d$
with every pair of distinct points at Manhattan distance~one.

Quantitatively, we obtain
\[
                  e(\ell_1^d)\geq c\,d\sqrt{\log\log d}
\]
for infinitely many dimensions $d$, where $c>0$ is an absolute
constant. This establishes that the $O(d\log d)$ upper bound of
Alon and Pudl\'ak cannot be improved to a linear bound. We also
disprove Alon's conjectured linear bound on the torus for $p=1$.

Together with earlier results, this completes the resolution of
Kusner's conjecture. Hence the conjecture holds in every dimension
precisely for $2\leq p\leq4$.
The counterexample is formalised in Lean.
\end{abstract}
\maketitle

\section{Introduction}

How many coordinates are needed to place $n\ge2$ points at mutual
distance one? For Euclidean distance the answer is $n-1$. For Manhattan
distance the $2d$ points $\pm e_1/2,\ldots,\pm e_d/2$ in $\R^d$ show
that $\lceil n/2\rceil$ coordinates suffice.

Kusner asked whether this bound is sharp for every $n$, a question
recorded by Guy \cite[Problem~0, p.~197]{Guy} in 1983. We show that
for every $\varepsilon>0$, fewer than $\varepsilon n$ coordinates
suffice for arbitrarily large $n$.

\begin{theorem}\label{thm:main}
For every integer $r\ge0$ there exist an integer $d>0$ and a set
$A\subset\R^d$ of cardinality $rd+1$ such that
\[
 \sum_{j=1}^d |x_j-y_j|=1\qquad(x,y\in A,\ x\ne y).
\]
\end{theorem}

Write $e(\ell_p^d)$ for the maximum size of an equilateral set in
real $\ell_p^d$. Kusner's conjecture that $\equi=2d$ was proved for
$d=4$ by Koolen, Laurent and Schrijver \cite[Proposition~8 and Theorem~9]{KLS}
and for $d=5,6$ by Gallinger \cite[Theorem~1.1]{Gall}.
Alon and Pudl\'ak \cite[Theorem~1.3]{AP} reduced the general upper
bound from $2^d-1$ to $O(d\log d)$.

Taking $r=2$ disproves Kusner's conjecture. Even $3d$ equilateral
points in every sufficiently large dimension would leave open whether
$\equi=O(d)$. Letting $r$ vary rules this out, answering
\cite[Question~6.1]{GXZ} for $p=1$.

For $1<p<\infty$ Kusner conjectured $e(\ell_p^d)=d+1$
\cite[Conjecture~1.2]{AP}. Swanepoel \cite[Theorem~2]{S}
disproved this for $1<p<2$ and Ge, Xu and Zhou
\cite[Theorem~1.2]{GXZ} proved it for $2\le p\le4$.
Chalmers \cite{Ch} gave the first counterexample in the range $2<p<\infty$
(Guy's Problem~1 \cite[p.~197]{Guy}), with $58$ points in $\ell_p^{56}$
throughout an open interval about~$5$. For all $p>4$, see
\cite[Theorem~1.2]{X}. Thus the conjecture holds in all dimensions precisely for $2\le p\le4$.

The distinction between $2d$ and a linear bound also arises on the
torus $T^d=(\R/\mathbb Z)^d$. For the sum of cyclic distances,
Alon \cite[Theorem~1.2]{A} proved that the equilateral number
$e_1(T^d)$ is at least $2d+1$ whenever $2d+1$ is prime.
He conjectured \cite[\S3]{A} that $e_1(T^d)=O(d)$. The following
corollary also answers \cite[Question~6.2]{GXZ} in the negative.

\begin{corollary}\label{cor:torus}
$\sup_d e_1(T^d)/d=\infty$.
\end{corollary}
\begin{proof}
Each coordinate of $A$ has range at most one. Translate the minima
to zero and divide by three. On $[0,1/3]$ the cyclic distance
$\min\{|x-y|,1-|x-y|\}$ equals $|x-y|$.
\end{proof}

How might one improve on the signed basis? In our work on linear
excess \cite[Theorem~1]{CZ} we showed that for fixed $p>4$,
$e(\ell_p^d)\ge(1+c_p)d$ for some $c_p>0$ and all sufficiently
large $d$. We joined copies of an equilateral set on a sphere of
radius $\rho$ with common distance $D$ satisfying $D^p>2\rho^p$
\cite[Lemma~4]{CZ}. For $p=1$ the triangle inequality rules this out.

Our attempts to prove the conjecture led us to suspect it was false.
For $n$ points at mutual distance one the sum of the pairwise distances is
$\binom n2$. In the scaled signed basis $\{\pm e_i/2\}$ each coordinate
contributes $n-1$. If this were an upper bound for each coordinate,
we would have $\binom n2\le d(n-1)$ and hence $n\le2d$.

In the signed basis each gap between consecutive values of a coordinate
isolates one point. A gap near the middle would separate many more
pairs. To make room for it, we want two groups of points farther apart
within each group than across the two groups.

Start with the incidence vectors of six rows and seven columns of a
$7\times7$ array.
Each pair within a family is at distance $14$.
Mixed pairs are at distance $12$, since a row and a column meet once.
Extend each row vector by $1$ and each column vector by $0$.
Now add two points $a,b$ that vanish on the array and end in $0,1$,
respectively. The distances from $a$ to a row, a column and $b$ are
$8,7,1$. To bring them up to $14$, give $a$, the rows, the columns and
$b$ the values $0,6,7,13$ in a final coordinate. All distances are now $14$.

The three gaps in this coordinate separate $14,56,14$ pairs.
After division by $14$ its contribution is
$(6\cdot14+56+6\cdot14)/14=16>14=n-1$.
But we used fifty other coordinates. We need the \emph{average}
contribution, in units of $n-1$, to be large, since it equals $n/(2d)$.
We shall reuse a coordinate with a large contribution by translating
the labels. This permutes the pairs and preserves the sum.

\section{Cuts and characters}\label{sec:reduction}

A cut separates a set from its complement. Cutting at each gap
expresses a coordinate, up to a constant, as a weighted sum of
indicators of nested sets \cite[\S2]{KLS}. For
$S_0\subseteq\cdots\subseteq S_{k-1}$ and $w_i>0$, put
$f=\sum_i w_i\ind_{S_i}$. All nonzero indicator differences for a
fixed pair have the same sign, so
\[
 |f(x)-f(y)|=\sum_i w_i\big(\ind_{S_i}(x)-\ind_{S_i}(y)\big)^2 .
\]

How can we use many cuts in each coordinate and still separate every
pair by the same total weight? Let $V$ be a vector space of size $N$ over $\F_2$.
Write $\chi_b(x)=(-1)^{b(x)}$ for $b\in V^*$ and
$\Delta g=g(x)-g(y)$ for any function $g$ on $V$. For $x\ne y$ exactly half the characters
change sign, since $b\mapsto b(x-y)$ is a nonzero linear functional.
Thus $\sum_b(\dchi b)^2=2N$. Using one coordinate per nonconstant
character would give only $N$ points in $N-1$ dimensions.

We first allow unequal weights. Consider maps $f_0\colon V\to\R^{d_0}$
such that
\[
 \|f_0(x)-f_0(y)\|_1=\sum_{b\in V^*}e_b(\dchi b)^2 ,
 \qquad e_0=0,
\]
where each $e_b$ is zero or a positive divisor of a common integer $C>0$.
Put $S=\sum_b e_b$. If $e_b=C$ for all $b\ne0$, then $S/C=N-1$
and all distances are $2CN$. We first make $S/(Cd_0)$ large.

\begin{proposition}[Construction]\label{prop:block}
For each integer $r\ge1$ there exist $V,f_0,C$ and weights as above
with $N\ge4r$, $d_0\ge1$ and $S\ge4rCd_0$.
\end{proposition}

To equalise the weights, we shall group $C/e_b$ copies of each positive weight $e_b$.

\begin{proposition}[Equalisation]\label{prop:pack}
Given such a map with $S>0$, for every power of two
$R\ge\max\{N,S\}$ there are $n=NR^N$ equilateral points in
$\ell_1^d$ for some $d>0$ with
\[
 \frac dn\le\frac{Cd_0}{S}+\frac1N+\frac SR .
\]
\end{proposition}

\begin{proof}[Proof of Theorem~\ref{thm:main}]
For $r\ge1$ apply Proposition~\ref{prop:pack} to the map in
Proposition~\ref{prop:block}, taking $R\ge\max\{N,4rS\}$.
Each term is at most
$1/(4r)$, so $n>rd$. Retain $rd+1$ points and rescale to distance
one. For $r=0$ take a singleton in $\R$.
\end{proof}

\section{Translates of nested cuts}\label{sec:shared}

We prove Proposition~\ref{prop:block}. Expanding the indicators in
characters introduces mixed terms. Taking all translates $f(x+t)$,
$t\in V$, cancels them by orthogonality but costs one coordinate per
point. Instead we use the same subgroup of $L$ translations for all
$k$ cuts. Each cut contributes at least $L/2$ to the weight. At most
$L$ more coordinates will cancel the remaining mixed terms and adjust
the weights. Thus $S/d_0\ge k/4$, so we take $k=16rC$.

Fix $r\ge1$, $B=2^{10}$ and $C=16B^2=2^{24}$. At stage $i$ we mark $s_i$
points in a space of size $L$. For $0\le i<k$ set
\[
 j=2k+2,\quad u=2^j,\quad \Lambda=j(k+1),\quad
 t_i=16\Lambda+2ji,\quad s_i=2^{2t_i}.
\]
The rapid growth of $s_i$ limits the contribution of earlier stages
to each cut. Set $m=80\Lambda$, $Q=2^m$, $H=Q^2$ and $L=Hu$.
Then $t_i\le18\Lambda$ and $2t_i\le2m<2m+j\le13t_i$.
For the disjointness and coordinate counts, respectively, we use
\begin{equation}\label{eq:params}
 k\max_i s_i^2\le 2^{j+72\Lambda}<Q,\qquad
 u=4(2^k)^2\ge 2k^2+k.
\end{equation}
Indeed $k\le2^k$ and $j\le \Lambda$.

\subsection*{Character sums}
On any finite binary vector space $X$ use the normalisation
\[
 \widehat g(a)=\frac1{|X|}\sum_{x\in X}g(x)\chi_a(x)
 \qquad(a\in X^*).
\]
For a finite field of characteristic two, identify its additive
dual with the field via $(a,x)\mapsto\lambda(ax)$, where $\lambda$
is a fixed nonzero binary linear functional. Multiplication by a
nonzero element is bijective, so the pairing is nondegenerate.

Put $F=\GF(Q)$, $Z=\F_2^j$, and $W=F^2\times Z$, so
$\card{W}=L$.
Our main weights will be squares of the normalised sums below.

\begin{lemma}\label{lem:marks}
For each $i$ there is a set $D_i\subset W$ of $s_i$ points
whose projections onto $F^2$ are distinct. For every nonzero
$a\in W^*$,
\[
 2^{-t_i}\sum_{v\in D_i}\chi_a(v)
 \ \in\ \{0\}\cup\{\pm2^h:0\le h\le10\}.
\]
These properties persist under translations.
\end{lemma}
\begin{proof}
Let $t=t_i$, $K=\GF(2^t)$. Use the following family in $K^{13}$.
\[
 (x,y,xy,x^2y,x^4y,\ldots,x^{2^{10}}y),\qquad x,y\in K.
\]
Project by a binary linear surjection onto $W$. In binary bases,
keep all $2t$ bits of $x,y$ among the first $2m$ output bits
and use distinct remaining input bits for the other positions. The
dimension inequalities allow this and guarantee distinct projections.

Each nontrivial character pulls back to a nontrivial one, whose
exponent on these points has the form
\[
 \lambda\!\left(\alpha x+yP(x)\right),\qquad
 P(x)=\beta+\sum_{h=0}^{10}\gamma_h x^{2^h}.
\]
Summing over $y$ gives $2^t$ times the sum of
$(-1)^{\lambda(\alpha x)}$ over the roots of $P$. If $P$ is
the zero polynomial then $\alpha\ne0$ and the sum vanishes. Otherwise
there are at most $2^{10}$ roots. A nonempty root set is a coset of
a binary subspace since $P-\beta$ is additive. The sign sum is zero
or plus or minus the size of the coset. Translation only changes the
overall sign.
\end{proof}

\subsection*{The sets and their translates}
Let
\[
 V=F^3\times Z^k,\quad N=\card{V}=Q^3u^k,\quad
 x=(p,q,h,z_0,\ldots,z_{k-1}).
\]
Choose distinct $c_0,\ldots,c_{k-1}\in F$, possible by
\eqref{eq:params}, and define
\[
 \pi_i(p,q,h)=(p+c_i h,q+c_i^2h),\qquad
 V_i(x)=(\pi_i(p,q,h),z_i).
\]
Let $A_i$ be the projection of $D_i$ onto $F^2$. Define
\[
 E_i=\{x:\pi_i(p,q,h)\in A_i\},\qquad
 P_i=\{x:V_i(x)\in D_i\}\subset E_i .
\]

\begin{lemma}\label{lem:disjoint}
The sets $D_i$ can be translated in their second $F$-coordinate
so that the $E_i$ are pairwise disjoint.
\end{lemma}
\begin{proof}
Suppose the prescribed values of $\pi_i,\pi_{i'}$, for $i\ne i'$,
are $(a,b),(a',b')$. Adding the two first coordinates gives
$a+a'=(c_i+c_{i'})h$, so a necessary condition is
\[
 b+b'=(c_i+c_{i'})(a+a').
\]
Place the sets in order. Each pair consisting of one old and one
incoming point rules out only one value of the incoming translation.
At most $k\max_i s_i^2<Q$ values are forbidden.
\end{proof}

Fix these translates and set $S_\ell=P_\ell\cup\bigcup_{i<\ell}E_i$.
Since $P_\ell\subset E_\ell$, the sets are nested. By including each
earlier $E_i$ in full, we ensure that $S_\ell$ depends on just one
of the $Z$-coordinates, namely $z_\ell$.

Embed $W$ in $V$ by
\begin{equation}\label{eq:diagonal}
 \iota(a,b,z)=(a,b,0,z,\ldots,z),\qquad T=\iota(W).
\end{equation}
The $z_i$ in a label vary independently, but we add the same $z$
to all of them. Thus $|T|=L$ and
$V_i(x+\iota(t))=V_i(x)+t$ simultaneously for every $i$.
Thus $\chi_b(V_i(x+\iota(t)))=\chi_b(V_i(x))\chi_b(t)$ for
$b\in W^*$, with the same factor $\chi_b(t)$ at every stage.

\subsection*{The Fourier supports}
For the three field coordinates use the same functional on $F$.
Every character of $F^2$ pulled back by $\pi_i$ has frequency in
the plane
\[
 Y_i=\{(a,b,c_i a+c_i^2 b,0):(a,b)\in F^2\}\subset V^*.
\]
Call a nonzero frequency in the union of the $Y_i$ a
\emph{selector}. Each belongs to at most two of these planes. Indeed,
for a fixed $(a,b,g,0)$ with $(a,b)\ne(0,0)$, the equation
$ac+bc^2=g$ has at most two solutions. A \emph{main frequency}
of $i$ is obtained by replacing the last zero in the definition of
$Y_i$ by a tuple having a nonzero member of $Z^*$ in position
$i$ alone. By inversion on $W$, the Fourier expansion of
$\ind_{P_i}$ uses only frequencies in $Y_i$ and main frequencies
of $i$. That of $\ind_{E_i}$ uses only $Y_i$.

Restriction to $T$ keeps the first two indices, drops the third
and sums the $Z^*$-entries. Neither type restricts to zero. Only
main frequencies retain a nonzero $Z^*$-entry.

\subsection*{The distance formula}
For the nested sets above put
\[
 f=\frac1L\sum_{\ell=0}^{k-1}w_\ell\ind_{S_\ell},\qquad
 w_\ell=\frac{L^2}{s_\ell}.
\]
Give each label $x\in V$ the $L$ scalar coordinates $f(x+\iota(t))$,
$t\in W$. By the cut identity in Section~\ref{sec:reduction},
the distance in these coordinates is
\[
 \frac1L\sum_{t\in W}\sum_\ell w_\ell
   \big(\ind_{S_\ell}(x+\iota(t))-\ind_{S_\ell}(y+\iota(t))\big)^2.
\]
On expanding the indicators, a pair of frequencies $a,b$ contributes
a factor $\chi_a(\iota(t))\chi_b(\iota(t))$. Its average is one if
$a|_T=b|_T$ and zero otherwise. We obtain
\begin{equation}\label{eq:gram}
 \sum_{a,b\in V^*\setminus\{0\}}G_{ab}\dchi a\,\dchi b,\qquad
 G_{ab}=\ind_{\{a|_T=b|_T\}}\sum_\ell
      w_\ell\widehat{\ind}_{S_\ell}(a)\widehat{\ind}_{S_\ell}(b).
\end{equation}
Here $\widehat{\ind}_{S}$ denotes the transform of the indicator of $S$.
The constant term drops out.

Main frequencies from different stages can have the same restriction
to $T$ but never occur in the same cut. Within one stage their
restrictions are distinct and differ from every selector restriction.
Their rows are therefore diagonal. For $(a,b,\eta)\in W^*$ at
stage $i$ with $\eta\ne0$, the weight is
\[
 \frac1{s_i}\left(\sum_{v\in D_i}\chi_{(a,b,\eta)}(v)\right)^2 .
\]
Indeed, since $V_i$ is onto, the Fourier coefficient is the indicated
sum divided by $L$. The factor $L^2$ in $w_i$ cancels this denominator
after squaring. Lemma~\ref{lem:marks} gives weight zero or $4^h$ for
$0\le h\le10$.
By Parseval the sum of the squares of the unnormalised sums over
all $W^*$ is $Ls_i$. The part with $\eta=0$ is $Hs_i$
by Parseval on $F^2$ and distinctness of the projections. The
total main weight for each $i$ is therefore $H(u-1)$.

\subsection*{The selector rows}
For a selector $a\in Y_i$ let $v_i(a)$ be the character sum on
$A_i$ at the first two entries of $a$, divided by $2^{t_i}$.
Put $v_i(a)=0$ outside $Y_i$. Lemma~\ref{lem:marks} with $\eta=0$
gives $\abs{v_i(a)}\le B$. Passing from $P_i$ to $E_i$ allows
all $u$ values of $z_i$ in place of one. Since the $E_i$ are disjoint,
\[
 g_\ell(a):=\frac{L}{2^{t_\ell}}\widehat{\ind}_{S_\ell}(a)
 =v_\ell(a)+\sum_{i<\ell}u\,2^{t_i-t_\ell}v_i(a).
\]
For $i<\ell$ the multiplier $u2^{t_i-t_\ell}$ is at most
$1/u\le1/k$. Including the unit diagonal, the triangular matrix
of multipliers has row and column sums at most two.
A selector $a$ lies in at most two planes, so at most two columns
contribute, each at most $2B$ in total. For fixed $\ell$ and a prescribed restriction to $T$,
each plane contains at most one such selector, so the row sum gives
$2B$. Thus, with sums over selectors,
\begin{equation}\label{eq:row}
 \sum_\ell\abs{g_\ell(a)}\le4B,\qquad
 \sum_{b|_T=a|_T}\abs{g_\ell(b)}\le2B,\qquad
 \sum_b\abs{G_{ab}}\le8B^2<C .
\end{equation}
The last inequality follows from \eqref{eq:gram}, since
\[
 \sum_b\abs{G_{ab}}\le\sum_\ell\abs{g_\ell(a)}
 \sum_{b|_T=a|_T}\abs{g_\ell(b)}\le(4B)(2B).
\]

\begin{proof}[Proof of Proposition~\ref{prop:block}]
We shall add at most $L$ coordinates to obtain the distance
\begin{equation}\label{eq:energy}
 \sum_{b\in V^*} e_b(\dchi b)^2,\qquad
 e_0=0,\qquad e_b\in\mathbb Z_{\ge0},\qquad e_b>0\ \Longrightarrow\ e_b\mid C.
\end{equation}
Adding a coordinate can decrease a mixed coefficient even though
no distance decreases. We shall pair coefficients of opposite signs
whose indices have the same sum. Only selectors give nonzero mixed
terms. For each nonzero $h'\in V^*$ vanishing on $T$ we have
\begin{equation}\label{eq:zero}
 \sum_{\substack{a,b\ne0\\a+b=h'}}G_{ab}=0.
\end{equation}
In fact $\widehat{\ind}_{S_\ell}(h')=0$ since no nonzero frequency
in its support vanishes on $T$. The convolution of the Fourier
coefficients of $\ind_{S_\ell}$ with themselves at $h'$ is the
coefficient of $\ind_{S_\ell}^2=\ind_{S_\ell}$ there. The two
terms involving frequency zero vanish. All remaining pairs have
equal restrictions. Summing with the weights $w_\ell$ proves
\eqref{eq:zero}.

Work separately with each such $h'$. By symmetry the sum over unordered pairs is also
zero. If any nonzero terms remain, choose a positive entry at $\{a,b\}$
and a negative one at $\{c,d\}$. Let $\sigma$ be the smaller absolute
value. The pairs are disjoint since adding $h'$ to either index
gives its partner. Put
\[
 g_\pm=\tfrac12(\chi_a-\chi_b\ \pm(\chi_c+\chi_d)).
\]
Both functions are signs. Indeed $\chi_a\chi_b=\chi_c\chi_d$,
so exactly one of the two grouped terms in the numerator is nonzero,
with absolute value two. Add the two scalar coordinates
$4\sigma g_+$ and $4\sigma g_-$. Since
$\abs{\Delta g}=(\Delta g)^2/2$ for a sign, they contribute
\begin{align*}
 2\sigma\big((\Delta g_+)^2+(\Delta g_-)^2\big)
 =\sigma\big((\dchi a-\dchi b)^2+(\dchi c+\dchi d)^2\big).
\end{align*}
Each pair occurs in both orientations in \eqref{eq:gram}.
Thus $G_{ab},G_{ba}$ decrease by $\sigma$, $G_{cd},G_{dc}$
increase by $\sigma$, and all four diagonal entries increase by
$\sigma$. The sum for this $h'$ stays zero, so we can repeat until
all entries with that index sum vanish. Each step removes at least one unordered
entry and creates none. In each affected row the diagonal increases
by exactly the decrease in the sum of the absolute off-diagonal entries.
Thus the final selector diagonal equals the original absolute row sum.

There are at most $H$ selector restrictions and at most $k$
indices per restriction. Thus at most $H\binom{k}{2}$ transfers
are needed. If $\delta_a$ is the resulting diagonal at a selector $a$,
add the coordinate $2(C-\delta_a)\chi_a$. By \eqref{eq:row} we have
$\delta_a<C$, and this raises its weight to $C$. Hence \eqref{eq:params} gives
\[
  L\le d_0\le L+2Hk^2+Hk\le2L.
\]
Each positive main weight divides $C$. We have $N\ge k\ge4r$ and
\[
 S\ge kH(u-1)\ge kL/2\ge kd_0/4=4rCd_0.\qedhere
\]
\end{proof}

\section{Equalising the character weights}\label{sec:packing}

To prove Proposition~\ref{prop:pack} we need only \eqref{eq:energy}
and its realisation by $f_0$. We want each target frequency we use
to receive $C/e_b$ contributions from a single source $b$ of weight $e_b>0$.
Among $0\le c<C$ this is the size of one residue class modulo $e_b$.

Identify $V^*$ additively with $D=\GF(N)$ and put $E=\GF(R)$, where
$R\ge\max\{N,S\}$ is a power of two. Set
\[
 P=\lfloor R/S\rfloor,\qquad
 U=D\oplus E^D,\qquad n=\card{U}=NR^N .
\]
The final labels are the elements of $U^*$. Their characters are
indexed by $U$ via evaluation. Assign distinct tags
$\tau(p,b,j')\in E$ to the triples
\[
 0\le p<P,\qquad b\in D,\ e_b>0,\qquad 0\le j'<e_b .
\]
This requires $PS\le R$ tags. The index $j'$ records the residue of
$c$ modulo $e_b$. For a target $(w,z)\in U$ with $w\ne0$
we want $z(w)$ to record the tag and the remaining entries of $z$
to vary freely. For fixed $w\ne0$ the product $w(w+v)$ vanishes precisely
at $v=w$, yet for fixed $v$ it is binary linear in $w$.

Since $\log_2 R\ge\log_2 N$, choose a binary linear injection
$J:D\to E$. Put $\Psi_v(w)=J(w^2+vw)$. Its kernel is
$\{0,v\}$, a singleton when $v=0$.
For $v\ne0$ choose a binary linear functional $\lambda_v$ on
$D$ with $\lambda_v(v)=1$. Set $\lambda_0=0$.

Use one copy of the $d_0$ coordinates for each choice of
\[
 a\in D,\quad 0\le p<P,\quad 0\le c<C,\quad
 M\in E^D\ \text{with}\ \sum_{v\in D}M(v)=0 .
\]
Any $N-1$ entries of $M$ determine the last, so there are
$NPC R^{N-1}$ copies. For $a=0$ put all coordinates
of that copy at zero. Otherwise first fix, for every $v\in D$,
\[
 \theta_v=
 \begin{cases}
  \tau(p,v/a,c\bmod e_{v/a})&\text{if }e_{v/a}>0,\\
  0&\text{otherwise}.
 \end{cases}
\]
Now map a source frequency $b\in D$ to
\begin{equation}\label{eq:lift}
 \Phi(b)=\big(ab,\ (\Psi_v(ab)M(v)+\lambda_v(ab)\theta_v)_{v\in D}\big)\in U.
\end{equation}
The entire list of $\theta_v$ is fixed before $b$ varies, so this
is binary linear. At a final label $\xi\in U^*$ use the point
$f_0(\xi\circ\Phi)$ under the identification $(V^*)^*\cong V$.
Since $\chi_b(\xi\circ\Phi)=(-1)^{\xi(\Phi(b))}$, this replaces
each frequency $b$ in \eqref{eq:energy} by $\Phi(b)$ at the same
coordinate cost.

\subsection*{The weight of a character}
Fix $(w,z)\in U$ with $w\ne0$. A source $b$ with $e_b>0$ forces
$a=w/b$. For fixed $p,c$, the component at $v=w$ in
\eqref{eq:lift} is precisely $\tau(p,b,c\bmod e_b)$.
For all $v\ne w$ we have $\Psi_v(w)\ne0$, so the specified $z(v)$
determines $M(v)$ uniquely. The free entry $M(w)$ is then fixed
by the sum-zero condition.

If $z(w)$ is a used tag, it determines $p,b$ and the residue of
$c$ uniquely. There are exactly $C/e_b$ corresponding values
of $c$, each contributing weight $e_b$. The target receives
weight $C$. An unused tag receives zero. If $w=0$, no copy contributes, since $ab=0$ requires
$a=0$ or $b=0$.

For each of the $N-1$ nonzero choices of $w$ we have $PS$
choices for $z(w)$ and $R^{N-1}$ choices for the other components.
Exactly $(N-1)PSR^{N-1}$ targets have therefore been filled.

At each unfilled $a\in U$ add the coordinate $2C\chi_a$, including
a harmless constant for $a=0$. Every frequency now has weight $C$.
For any two distinct labels $\xi,\xi'$, exactly half the characters
have opposite signs. The total distance is therefore
\[
 C\sum_{a\in U}\big(\chi_a(\xi)-\chi_a(\xi')\big)^2=2Cn .
\]
Thus the $n$ points are distinct and their dimension is
\[
 d=NPC R^{N-1}d_0+n-(N-1)PSR^{N-1}.
\]
As $PS\le R$ and $R-PS<S$,
\[
 \frac dn=\frac{PS}{R}\frac{Cd_0}{S}+
 \frac1N+\left(1-\frac1N\right)\frac{R-PS}{R}
 \le \frac{Cd_0}{S}+\frac1N+\frac SR .
\]
This proves Proposition~\ref{prop:pack}.\hfill$\square$

\section{Concluding remarks}\label{sec:scale}

For the quantitative bound we need to control $n$ in terms of $r$.
We can take $R=N$. Indeed there are at most $kH$ selectors, so
$S\le kH(u-1)+CkH\le2kL$, since $u\ge C$. As $k\ge16r$ and
$u\ge2k^2$, we have $N/L=Qu^{k-1}\ge8rk$ and hence $N\ge4rS$.
Keep all $n=N^{N+1}$ points. Since $d/n\le3/(4r)$, we may add zero
coordinates to reach dimension $d_r=\lfloor3n/(4r)\rfloor$.
As $r\to\infty$,
\[
 \log_2 N=3m+jk=O(r^2),\qquad
 \log\log n=\log(N+1)+\log\log N=O(r^2).
\]
Since $d_r\to\infty$, $d_r\le n$ and $n/d_r\ge4r/3$, there is an
absolute constant $c>0$ such that
\[
 \equi\ge c\,d\sqrt{\log\log d}
 \qquad\text{for infinitely many }d.
\]

We mention without proof that a variant in which pairs of copies
share correction coordinates gives $\equi>2d$ for $d=2^{183}-1$.

What is the least dimension in which $\equi>2d$?
How close is the upper bound of Alon and Pudl\'ak to the true order
of growth of $\equi$?

\section*{Formalisation}
The Lean~4.34.1 kernel checked Theorem~\ref{thm:main} and the failure
of the $2d$ bound. The declarations
\texttt{real\_equilateral\_of\_\allowbreak any\_ratio} and
\texttt{kusner\_p\_one\_false} in \texttt{Audit.lean} depend only on
\texttt{propext}, \texttt{Classical.choice} and \texttt{Quot.sound}.
The introductory example, Corollary~\ref{cor:torus} and
Section~\ref{sec:scale} are outside the formalisation.

The formalisation is available at
\doi{10.5281/zenodo.25127648}{doi:10.5281/zenodo.25127648}.

\section*{AI declaration}
OpenAI's Astra helped us find and formalise the counterexample in Lean.
OpenAI's Astra also assisted with drafting the article.
The authors take full responsibility for the article.

\end{document}